\documentclass{article}
\usepackage{graphicx} 
\usepackage{fullpage}
\usepackage[colorlinks=true, citecolor=blue]{hyperref}
\usepackage{tikz}
\usepackage[font=small,labelfont=bf]{caption,subcaption}
\usepackage{array}
\newcolumntype{P}[1]{>{\centering\arraybackslash}p{#1}}

\newcommand{\drawpermutate}[1]{%
    \begin{tikzpicture}[scale=0.35]
        \foreach \coords in {#1}
        {
            \foreach \x/\y in \coords
            {
                \node[circle, fill, draw, inner sep=1pt] at (\x,\y){};
                \node at (\x,0) {\footnotesize $\y$};
            }

        }
    \end{tikzpicture}
}

\usepackage{float}

\usepackage{parskip}
\usepackage{setspace}
\usepackage{mathtools}
\usepackage{amsmath}
\usepackage{amssymb}
\usepackage{amsthm}

\usepackage[capitalize,nameinlink,noabbrev]{cleveref}

\makeatletter
\def\thm@space@setup{%
  \thm@preskip=\parskip \thm@postskip=0pt
}
\makeatother

\newtheorem{thm}{Theorem}[section]
\newtheorem{conj}[thm]{Conjecture}
\newtheorem{lem}[thm]{Lemma}
\newtheorem{prop}[thm]{Proposition}
\theoremstyle{definition}
\newtheorem{defn}{Definition}
\theoremstyle{remark}
\newtheorem{rem}{Remark}

\crefname{conj}{Conjecture}{Conjectures}
\crefname{thm}{Theorem}{Theorems}
\crefname{lem}{Lemma}{Lemmas}
\crefname{prop}{Proposition}{Propositions}

\AddToHook{env/thm/begin}{\crefalias{section}{thm}}
\AddToHook{env/conj/begin}{\crefalias{thm}{conj}}
\AddToHook{env/lem/begin}{\crefalias{thm}{lem}}
\AddToHook{env/prop/begin}{\crefalias{thm}{prop}}

\usepackage{tgpagella}
\usepackage[T1]{fontenc}

\usepackage[giveninits, maxbibnames=99, sorting=nyt, sortcites=true, style=numeric-comp, abbreviate=false]{biblatex}
\renewbibmacro{in:}{}
\DeclareFieldFormat[misc]{title}{\mkbibquote{#1}}

\DeclareFieldFormat[article]{volume}{\mkbibbold{#1}}
\DeclareFieldFormat{url}{\textsc{url}: \href{#1}{#1}}
\DeclareFieldFormat{doi}{\textsc{doi}: \href{http://dx.doi.org/#1}{#1}}
\DeclareFieldFormat{eprint:arxiv}{arXiv:\href{https://arxiv.org/abs/#1}{#1}}
\usepackage{authblk}

\title{23-1-4 avoiding permutations and the powered Catalan numbers}

\newcommand{\mcP}{\mathcal{P}}
\newcommand{\mcT}{\mathcal{T}}
\newcommand{\mcI}{\mathcal{I}}

\newcommand{\lmin}{\operatorname{lmin}}
\newcommand{\rmin}{\operatorname{rmin}}
\renewcommand{\deg}{\operatorname{deg}}
\newcommand{\zero}{\operatorname{zero}}
\newcommand{\asc}{\operatorname{asc}}
\newcommand{\rmax}{\operatorname{rmax}}
\newcommand{\rep}{\operatorname{rep}}
\newcommand{\parent}{\operatorname{par}}
\newcommand{\dep}{\operatorname{dep}}

\author{Nicholas Beaton\footnote{nrbeaton@proton.me} }
\author{Nathan Britt\footnote{britt.n@unimelb.edu.au}}
\affil{School of Mathematics and Statistics, The University of Melbourne, VIC 3010, Australia}

\begin{document}

\maketitle

\begin{abstract}
    It has been conjectured by several authors over the last decade that permutations avoiding the vincular pattern 23-1-4 are counted by the powered Catalan numbers (OEIS A113227). We prove this fact by means of a bijection with a class of labelled ordered trees which were defined by Callan in 2010. In doing so we also establish that a 5-tuple of statistics on 23-1-4 avoiding permutations has the same distribution as a set of statistics on Callan's labelled trees, and another set of statistics on inversion sequences avoiding the pattern 110. This partially settles a conjecture by Lin and Fu from 2021.
\end{abstract}

\section{Introduction}

\emph{Vincular} (or \emph{generalised}, or \emph{dashed}) permutation patterns were introduced by Babson and Steingr\'imsson in 2000 \cite{babson_generalized_2000} as a generalisation of classical permutation patterns. A dash between two entries of a pattern indicates that those entries need not occur consecutively, while the absence of a dash means that entries must appear consecutively. For example, a permutation $\pi$ contains the pattern 1-23-4 if there exist indices $i<j<k$ such that $\pi_i < \pi_j<\pi_{j+1} < \pi_k$ (that is, the `23' must be consecutive), and it avoids 1-23-4 if no such indices exist.\footnote{Note that sometimes the non-dashed elements are written with a bracket underneath, so 1-23-4 may also be written as $1\!\underbracket[0.5pt][1pt]{23}\!4$.}

For a pattern $P$, let $A_n(P)$ be the number of permutations of length $n$ which avoid $P$. We say that two patterns $P_1$ and $P_2$ are \emph{Wilf-equivalent} if $A_n(P_1) = A_n(P_2)$ for all $n$. The Wilf-equivalence classes for vincular patterns of length 3 were determined by Claesson \cite{claesson_generalized_2001}. For the classes of length 4  the Wilf-classification is almost complete -- see \cref{table:big} for what we believe to be the current state of affairs, with references and OEIS links included.

The focus of this work is the vincular pattern 23-1-4. It has appeared in conjectural form by a number of authors \cite{beaton_enumerating_2019,lin_120-avoiding_2021,cervetti_generating_2022,baxter_shape-wilf-equivalences_2013,baxter_wilf-equivalences_2015}, dating back to at least 2015, but has proven to be one of the more challenging patterns to deal with. Here we prove that it is Wilf-equivalent with the vincular patterns 1-23-4, 1-32-4, 1-34-2 and 1-43-2.

\subsection{Definitions and results}

Let $\mcP$ be the set of 23-1-4 avoiding permutations, and let $\mcP_n\subset \mcP$ be the set of those of size $n$. Let $\mcT_n$ be the set of \emph{increasing ordered trees with increasing leaves} of size $n$, i.e.\ labelled ordered trees on $n+1$ nodes, such that
\begin{itemize}
    \item the nodes are given the labels $0,\dots,n$,
    \item labels increase as one steps from the root upwards, and
    \item the labels of the leaves, read from left to right, form an increasing sequence.
\end{itemize}
For the rest of this work we will refer to such trees as \emph{Callan trees}, as they were introduced by Callan in 2010~\cite{callan_bijection_2010}. We similarly let $\mcT$ be the set of all Callan trees.

Let $c_{n,k}$ be the sequence defined by
\begin{equation}\label{eqn:cnk_recurrence}
\begin{cases} c_{0,0} = 1,  \\ 
c_{n,0} = 0, & n \geq 1, \\ 
c_{n,k} = c_{n-1,k-1} + k \displaystyle \sum_{j=k}^{n-1} c_{n-1,j}, & n \geq 1 \text{ and } 1 \leq k \leq n. 
\end{cases} 
\end{equation}
Then 
\begin{equation} \label{eqn:pn_from_cn}
p_n = \sum_{k=0}^n c_{n,k}
\end{equation}
is the sequence of \emph{powered Catalan numbers} (OEIS \href{https://oeis.org/A113227}{A113227}) \cite{oeis}. Its first few terms are
\[ (p_n)_{n \geq 0} = 1, 1, 2, 6, 23, 105, 549, 3207, 20577, 143239, 1071704, 8555388, 72442465, \dots \]

For a permutation $\pi$, let $\rmin(\pi)$ be the number of right-to-left minima of $\pi$.

\begin{conj}[Conjecture 23 in \cite{beaton_enumerating_2019}]\label{conj:conj_23}
The number of 23-1-4 avoiding permutations of size $n$ with $k$ right-to-left minima is $c_{n,k}$.
\end{conj}

For a Callan tree $T$, let $\deg(T)$ be the degree of the root. The following is proved in \cite{callan_bijection_2010}.

\begin{lem}
The number of Callan trees of size $n$ with root degree $k$ is $c_{n,k}$.
\end{lem}

An \emph{inversion sequence} of length $n$ is a sequence $e=(e_1,\dots,e_n)$ satisfying $0 \leq e_i <i$ for $i=0,\dots,n$. Inversion sequences can contain or avoid patterns in a similar manner to permutations. The study of pattern-avoiding inversion sequences was initiated in \cite{corteel_patterns_2016,mansour_pattern_2015}, and there have been many works since.

Let $\mcI_n$ be the number of 110 avoiding inversion sequences of size $n$, and for an inversion sequence $S$ let $\zero(S)$ be the number of zeros in $S$. The following is proved in \cite{beaton_enumerating_2019,corteel_patterns_2016}.

\begin{lem}[Proposition 18 in \cite{beaton_enumerating_2019}, Theorem 13 in \cite{corteel_patterns_2016}]
    The number of 110 avoiding inversion sequences of size $n$ with $k$ zeros is $c_{n,k}$.
\end{lem}

Note that 101 avoiding inversion sequences are also counted by the powered Catalan numbers, as shown in \cite{corteel_patterns_2016}. Moreover, inversion sequences can contain or avoid vincular patterns, and it is known \cite{lin_vincular_2020} that 12-0 avoiding inversion sequences are counted by the powered Catalan numbers, and in fact $c_{n,k}$ counts the number of 12-0 avoiding inversion sequences of length $n$ with $k$ zeros, as was conjectured in \cite{lin_vincular_2020} and proved in \cite{lin_120-avoiding_2021}.

\cref{conj:conj_23} was specified further in \cite{lin_120-avoiding_2021}. To state their conjecture, we need some further statistics. For a permutation $\pi$, let $\asc(\pi)$ be the number of ascents of $\pi$, and let $\lmin(\pi)$ (resp.\ $\rmax(\pi)$) be the number of left-to-right minima (resp.\ right-to-left maxima) of $\pi$. For an inversion sequence $S$, let $\max(S)$ be the number of values $i$ such that $S_i = i-1$, let $\rep(S)$ be the number of repeated values of $S$ (i.e.\ the number of positions $i$ such that $S_i = S_j$ for some $j<i$), and let $\rmin(S)$ be the number of right-to-left minima of $S$.

\begin{conj}[Conjecture 4.2 in \cite{lin_120-avoiding_2021}]\label{conj:lin_fu}
The quadruple $(\rmin, \lmin, \rmax, \asc)$ on $\mcP_n$ has the same distribution as $(\zero, \max, \rmin, \rep)$ on $\mcI_n$, for every $n$.
\end{conj}

We will define two more statistics on $\mcP_n$. Let $\pi_1$ be the first entry of $\pi$, and let $u(\pi)$ be one less than the \emph{smallest ascent top} of $\pi$ (unless $\pi$ has no ascents, in which case $u(\pi) = n$). Formally,

\[ u(\pi) = \begin{cases} n, & \pi = n(n-1)\cdots21 \\
\displaystyle \min_{2 \leq i \leq n}\{\pi_i : \pi_{i-1}<\pi_i\}-1, & \text{otherwise}. \end{cases}
\]

We will use the notation $F=F(\pi)$ to denote the following 5-tuple of statistics for 23-1-4 avoiding permutations:
\[ F = (\rmin, u, \pi_1, \asc, \lmin). \]

For Callan trees, we will similarly need a 5-tuple of statistics. For $T \in \mcT_n$, let
\begin{itemize}
    \item $f(T)$ be the smallest label of a leaf of $T$;
    \item $\parent(T)$ be one greater than the label of the parent of the node with label $n$;
    \item $\ell(T)$ be one less than the number of leaves of $T$; and
    \item $\dep(T)$ be the depth of node $n$, i.e.\ the number of edges between the root and the node with label $n$.
\end{itemize}
Then let $G = G(T)$ be the following 5-tuple of statistics for Callan trees:
\[ G = (\deg, f, \parent, \ell, \dep). \]
Our main theorem is the following.

\begin{thm}\label{thm:main_thm}
The 5-tuple $F$ on $\mcP_n$ has the same distribution as $G$ on $\mcT_n$ for every $n$.    
\end{thm}

This immediately implies \cref{conj:conj_23}. We will also partly settle \cref{conj:lin_fu}:

\begin{thm}\label{thm:pn_in_dist}
    The triple $(\rmin, \lmin, \asc)$ on $\mcP_n$ has the same distribution as $(\zero, \max,  \rep)$ on $\mcI_n$ for every $n$.
\end{thm}

Notably, we are at present not able to deal with $\rmax$ on $\mcP_n$, though we do believe that \cref{conj:lin_fu} is true.

A succession rule for $\mcI_n$ is given in \cite{beaton_enumerating_2019}, and one is given (informally) for $\mcT_n$ in \cite{callan_bijection_2010}. We will elaborate on these here, showing how to connect the tuple $G$ on $\mcT_n$ with statistics on $\mcI_n$. However \cref{thm:main_thm} will not be proved via a succession rule; instead we will construct a bijection between $\mcP_n$ and $\mcT_n$ which preserves the relevant statistics. We do not at present have a succession rule for $\mcP_n$.

\subsection{Other vincular patterns of length 4}

There are 144 vincular patterns of length 4, i.e.\ patterns of length 4 with one or two dashes. Including reversals, complements, and both, there are 40 non-equivalent vincular patterns. 
These fall into (conjecturally) 17 Wilf-equivalence classes, which we list in \cref{table:big}.

\begin{table}[p]
\caption{The 40 non-equivalent vincular patterns of length 4. The references given are where (we believe) the Wilf-equivalences were proven.
Note that the OEIS pages contain a number of references to other works, and we refer interested readers to those pages.}\label{table:big}
\centering
{\small
\begin{tabular}{P{5cm} c c p{3.5cm}}
patterns & counts & OEIS & notes \\[1ex] \hline \\[-2mm]
1-23-4 $\equiv$ 1-32-4 $\equiv$ 1-34-2 $\equiv$ 1-43-2 $\equiv$ 23-4-1 & $1, 2, 6, 23, 105, 549, 3207, 20577,\dots$ & \href{https://oeis.org/A113227}{A113227} & \cite{elizalde_asymptotic_2006,kitaev_partially_2005,callan_bijection_2010,baxter_shape-wilf-equivalences_2013}, this paper \\[4ex]
123-4 $\equiv$ 321-4 & $1, 2, 6, 23, 108, 598, 3815, 27532,\dots$ & \href{https://oeis.org/A071076}{A071076} & \cite{elizalde_asymptotic_2006, kitaev_partially_2005} \\[2ex]
132-4 $\equiv$ 231-4 $\equiv$ 312-4 $\equiv$ 213-4 $\equiv$ 142-3 $\equiv$ 241-3 & $1, 2, 6, 23, 107, 585, 3671, 25986,\dots$ & \href{https://oeis.org/A071075}{A071075} & \cite{elizalde_asymptotic_2006,kitaev_partially_2005,baxter_wilf-equivalences_2015,baxter_shape-wilf-equivalences_2013}\\[4ex]
124-3 $\equiv$ 134-2 & $1, 2, 6, 23, 107, 584, 3660, 25910\dots$ & \href{https://oeis.org/A200403}{A200403} & \cite{baxter_wilf-equivalences_2015}\\[2ex]
143-2 & $1, 2, 6, 23, 107, 582, 3622, 25369,\dots$ & \href{https://oeis.org/A200404}{A200404} & \\[2ex]
214-3 & $1, 2, 6, 23, 107, 583, 3637, 25548,\dots$ & \href{https://oeis.org/A200405}{A200405} & \\[2ex]
12-34 $\equiv$ 12-43 $\equiv$ 21-43 & $1, 2, 6, 23, 107, 585, 3669, 25932,\dots$ & \href{https://oeis.org/A113226}{A113226} & \cite{elizalde_asymptotic_2006, kitaev_partially_2005} \\[2ex] 
1-24-3 $\equiv$ 1-42-3 & $1, 2, 6, 23, 104, 532, 3004, 18426,\dots$ & \href{https://oeis.org/A137538}{A137538} & \cite{baxter_wilf-equivalences_2015} \\[2ex]
12-3-4 $\equiv$ 12-4-3 $\equiv$ 21-3-4 $\equiv$ 21-4-3 & $1, 2, 6, 23, 105, 550, 3228, 20878,\dots$ & \href{https://oeis.org/A200406}{A200406} & \cite{baxter_shape-wilf-equivalences_2013} \\[2ex]
13-2-4 $\equiv$ 31-2-4 & $1, 2, 6, 23, 104, 532, 3005, 18453,\dots$ & \href{https://oeis.org/A137539}{A137539} & \cite{baxter_wilf-equivalences_2015} \\[2ex]
13-4-2 $\equiv$ 2-4-13 & $1, 2, 6, 23, 104, 531, 2982, 18109,\dots$ & \href{https://oeis.org/A110447}{A110447} & \cite{baxter_wilf-equivalences_2015} \\[2ex]
2-14-3 $\equiv$ 2-41-3 & $1, 2, 6, 23, 104, 530, 2958, 17734,\dots$ & \href{https://oeis.org/A117106}{A117106} & \cite{bouvel_semi-baxter_2018} \\[2ex]
14-2-3 $\equiv$ 3-2-14 & $1, 2, 6, 23, 104, 530, 2958, 17734,\dots$ & ? & \cite{baxter_wilf-equivalences_2015}, conjecturally Wilf-eq to 2-14-3 \\[2ex]
13-42 & $1, 2, 6, 23, 105, 550, 3228, 20874,\dots$ & none & \\[2ex]
13-24 & $1, 2, 6, 23, 105, 550, 3231, 20960,\dots$ & none & \\[2ex]
24-13 & $1, 2, 6, 23, 105, 550, 3231, 20960,\dots$ & none & counts appear to be the same as 13-24 \\[2ex]
23-14 & $1, 2, 6, 23, 106, 567, 3436, 23184,\dots$ & none & \\[2ex]
14-32 & $1, 2, 6, 23, 106, 568, 3457, 23491,\dots$ & none & \\[2ex]
1-4-32 & $1, 2, 6, 23, 105, 550, 3227, 20853,\dots$ & none & 
\end{tabular}
}
\end{table}

The patterns 2-14-3 and 2-41-3 are known \cite{bouvel_semi-baxter_2018} to be Wilf-equivalent, as are 14-2-3 and 3-2-14 \cite{baxter_wilf-equivalences_2015}. These pairs are conjectured to be Wilf-equivalent to one another but this has not been proved (this conjecture appears in the literature, for example in \cite[Conjecture 22 (2)]{baxter_wilf-equivalences_2015}). The sequences for 13-24 and 24-13 appear to be the same, but this sequence does not appear in the OEIS, and we are not aware that this Wilf-equivalence has been conjectured in the literature.

1-23-4 avoiding permutations are counted by Callan in \cite{callan_bijection_2010}, and are equinumerous with Callan trees. A number of other combinatorial classes are considered in \cite{callan_bijection_2010}, including restricted classes of Stirling permutations and Gessel permutations, as well as valley-marked Dyck paths. The latter are also discussed in \cite{beaton_enumerating_2019}, as are 110 avoiding inversion sequences and steady paths, a generalisation of Dyck paths where north-west steps are sometimes allowed.

There are four vincular patterns of length 4 which (prior to this work) are known to be Wilf-equivalent and are counted by the powered Catalan numbers, OEIS sequence \href{https://oeis.org/A113227}{A113227}. They are 1-23-4, 1-32-4, 1-34-2, and 1-43-2.
\begin{itemize}
    \item The Wilf-equivalence of 1-23-4 and 1-32-4 is established in \cite{elizalde_asymptotic_2006,kitaev_partially_2005}.
    \item The fact that 1-23-4 avoiding permutations are counted by $p_n$ (as given in \eqref{eqn:pn_from_cn}) is established in \cite{callan_bijection_2010}, by means of a (complicated) bijection with Callan trees.
    \item The equivalence of the above with 1-34-2 and 1-43-2 is established in \cite{baxter_shape-wilf-equivalences_2013} (see also \cite{baxter_enumeration_2012}).
    \item A generating tree for 1-23-4 avoiding permutations, involving two labels, is presented in \cite{duchi_generating_2018}.
    \item A generating tree for 1-32-4 avoiding permutations, involving a single label (identical to $\Omega_\text{pCat}$ in \eqref{eqn:sr_pcat}) is given in \cite{cervetti_generating_2022}. The label $(k)$ of a permutation $\pi$ is the number of right-to-left maxima of $\pi$ to the right of 1.
    \item Connections between the patterns 1-23-4 and 1-34-2 and steady paths are studied in \cite{beaton_enumerating_2019}, and similar connections between 1-34-2 and 1-43-2 and constrained lattice paths are explored in \cite{frosini_constrained_2025}.
\end{itemize}

The conjecture that 23-1-4 avoiding permutations are also counted by $p_n$ appears in a number of publications, including \cite[Conjecture 23]{beaton_enumerating_2019}, \cite[Conjectures 4.1--4.3]{lin_120-avoiding_2021}, \cite[p3]{cervetti_generating_2022}, \cite[Conjecture 2]{baxter_shape-wilf-equivalences_2013} and \cite[Conjecture 22 (1)]{baxter_wilf-equivalences_2015}.

The main goal of the paper is to prove \cref{thm:main_thm}. The remainder of the paper is as follows. In \cref{sec:succession_rules} we remind the reader of the succession rule for Callan trees as given in \cite{callan_bijection_2010}, and then generalise it to account for all the statistics in $G$. We then do the same for 110 avoiding inversion sequences. In \cref{sec:incorrect_bijection} we propose a bijection from $\mcP_n$ to $\mcT_n$ which turns out to be incorrect. However an example will make clear what needs to be done to fix this bijection. In \cref{sec:theta} we define a useful bijective map from $\mcT_n$ to itself, and then in \cref{sec:correct_bijection} we bring together the ideas from \cref{sec:incorrect_bijection,sec:theta} to define a valid bijection. Finally in \cref{sec:open_questions} we discuss some open questions.

Some Python code (generated by Claude Opus 5.5 -- see the AI Declaration at the end of this manuscript) for implementing the maps $\theta$, $\Psi$ and $\Lambda$ will be included as ancillary files on the arXiv. 

\section{Succession rules}\label{sec:succession_rules}

We first start by elaborating the succession rule for $\mcT_n$ as given in \cite{callan_bijection_2010}. Given a tree $T$ of size $n$, one constructs trees of size $n+1$ by either
\begin{itemize}
    \item attaching a new leaf on the left of $T$, giving it label 1, and increasing all other labels by 1; or
    \item selecting $j$ consecutive children of the root, inserting a node with label 1 under them, and increasing all other labels by 1.
\end{itemize}
These operations are clearly reversible (find the node with label 1: if it is a leaf, delete it, else contract it; then decrease all labels by 1). It is easy to see that the resulting tree is a valid Callan tree. Moreover if we only track $\deg$ then the resulting succession rule is identical to $\Omega_\text{pCat}$ as given in \cite[Proposition 19]{beaton_enumerating_2019}:
\begin{equation} \label{eqn:sr_pcat}
\Omega_\text{pCat} = \begin{cases} (1) \\ (k) \leadsto (1),(2)^2,\dots,(k)^k,(k+1). \end{cases}
\end{equation}
Here one simply sets $k=\deg$. (Note that the exponents indicate how many times a label is repeated.)

We can expand this growth rule so as to track all 5 statistics in $G$. Observe:
\begin{itemize}
    \item $\deg$ is as per $k$ in $\Omega_\text{pCat}$ above;
    \item $f$ becomes 1 if we attach a new leaf, otherwise $f$ always increases by 1;
    \item if $\parent=1$ and we attach a new leaf or do not select the rightmost root child when inserting 1, $\parent$ stays as 1; otherwise $\parent$ increases by 1;
    \item $\ell$ increases by 1 when attaching a new leaf, otherwise it stays the same;
    \item $\dep$ increases by 1 if the rightmost root child is selected when inserting 1, otherwise it stays the same.
\end{itemize}

We get the following succession rule (we start with the size 1 tree).
\[
\Omega_\mcT = \begin{cases} 
(1,1,1,0,1) \\[2ex] 
(\deg,f,1,\ell,\dep) \leadsto (\deg+1,1,1,\ell+1,\dep) \\ 
(\deg,f,\parent,\ell,\dep) \leadsto (\deg+1,1,\parent+1,\ell+1,\dep), & \parent \geq 2 \\[2ex] 
(\deg,f,\parent,\ell,\dep) \leadsto (j,f+1,\parent+1,\ell,\dep+1), & j\in[1,\deg] \\[2ex]
(\deg,f,1,\ell,\dep) \leadsto (j,f+1,1,\ell,\dep)^{j-1}, &  j\in[2,\deg] \\
(\deg,f,\parent,\ell,\dep) \leadsto (j,f+1,\parent+1,\ell,\dep)^{j-1}, & \parent \geq2, \; j\in[2,\deg].
\end{cases}
\]
The first line above is the size 1 tree. The second and third correspond to inserting a new leaf. 
The fourth corresponds to selecting the rightmost $\deg-j+1$ children of the root and inserting 1 under them (including possibly all root children). The final two lines correspond to selecting $\deg-j+1$ children of the root (possibly including the first but not the last) and inserting 1 under them. 

It is easy to check that by disregarding all statistics except $\deg$, the rule $\Omega_\mcT$ reduces to $\Omega_\text{pCat}$.

The succession rule for $\mcI_n$ given in \cite{beaton_enumerating_2019} uses the method that is now called \emph{growing on the left} \cite{corteel_patterns_2016,testart_generating_2025}. It works as follows. Given a sequence $S$ of size $n$, one constructs a sequence of size $n+1$ by
\begin{itemize}
    \item increasing all non-zero entries of $S$ by 1; then
    \item selecting $j$ (possibly zero) of the rightmost zeros of $S$ and increasing them by 1; then
    \item optionally, selecting one other zero of $S$ and increasing it by 1; and then finally
    \item prepending a 0 to the start of the sequence.
\end{itemize}

We will use two more statistics on inversion sequences:
\begin{itemize}
    \item $h(S)$ is the position of the highest maximum of $S$, i.e.
    \[ h(S) = \max_{1\leq i \leq n} \{i : S_i = i-1 \}; \]
    \item $m(S)$ is the smallest empty value of $S$, i.e.
    \[ m(S) = \min_{0 \leq i \leq n} \{i : i \notin S\}. \]
    Note that if $S$ has no empty values, i.e. $S=012\cdots(n-1)$, then $m(S) = n$.
\end{itemize}

Then we define the 5-tuple on inversion sequences $H = H(S)$ by
\[ H = (\zero, m, h, \rep, \max).\]

We can now generalise the succession rule for $\mcI_n$, constructed by growing inversion sequences on the left. Observe that when growing an inversion sequence $S$ on the left:
\begin{itemize}
    \item $\zero$ is determined by how many zeros of $S$ we increment;
    \item if we do not increment any zeros of $S$ then $m=1$; otherwise $m$ increases by 1;
    \item if $h=1$ and we do not increment the first zero of $S$ then $h$ stays as 1; otherwise $h$ increases by 1;
    \item if we do not increment any zeros then $\rep$ increases by 1; otherwise $\rep$ stays the same;
    \item if we increment the first zero then $\max$ increases by 1; otherwise $\max$ stays the same.
\end{itemize}

We get the following succession rule:
\[
\Omega_\mcI = \begin{cases} 
(1,1,1,0,1) \\[2ex]

(\zero, m, 1, \rep, \max) \leadsto (\zero+1,1,1,\rep+1,\max), \\
(\zero, m, h, \rep, \max) \leadsto (\zero+1, 1, h+1, \rep+1, \max), & h \geq 2 \\[2ex]

(\zero, m, h, \rep, \max) \leadsto (j, m+1, h+1, \rep, \max+1), & j\in[1,\zero] \\[2ex]

(\zero, m, 1, \rep, \max) \leadsto (j, m+1, 1, \rep, \max)^{j-1}, & j \in [2,\zero] \\
(\zero, m, h, \rep, \max) \leadsto (j, m+1, h+1, \rep, \max)^{j-1}, & h\geq 2, \; j\in[2,\zero].
\end{cases}
\]
The first line in $\Omega_\mcI$ is the single inversion sequence of size 1. The second and third lines correspond to the case where we do not increment any zeros. The fourth line describes incrementing the first zero as well as $\zero-j$ other zeros on the right. The final two lines correspond to leaving the first zero as is, incrementing $\zero-j$ zeros on the right, and one other zero somewhere else.

\begin{thm}\label{thm:H_G_isomorphic}
    The 5-tuple $H$ on $\mcI_n$ has the same distribution as $G$ on $\mcT_n$ for every $n$.
\end{thm}

\begin{proof} 
It is clear that $\Omega_\mcT$ and $\Omega_\mcI$ are isomorphic: simply rename all the statistics from those in $G$ to those in $H$.
\end{proof}

\section{A promising but incorrect bijection}\label{sec:incorrect_bijection}

We first outline a provisional map $\Gamma$ from $\mcP_n$ to $\mcT_n$ which \emph{does not} work. However, the problem that arises will help to motivate the definition of the map $\theta$ from $\mcT_n$ to itself in \cref{sec:theta}. This will then allow us to correct the issue with $\Gamma$, and define the correct bijection $\Psi$ in \cref{sec:correct_bijection}.

In an earlier investigation of \cref{conj:lin_fu}, we deduced that the statistic $\lmin$ on $\mcP_n$ (in some sense relating to the ``left'' side of a permutation) matched with $\dep$ on $\mcT_n$ (relating to the ``right'' side of a tree). This suggests that in a ``factorisation'' argument, where a permutation $P$ is split at 1 to give $P= L1R$ (where $L$ and $R$ are partial permutations of $[n]$) and then mapped to a tree of the form $T=UV$ (more detail below), that $L$ should correspond to $V$ and $R$ should correspond to $U$.

A natural way to split a tree $T=UV$ is at either the leftmost subtree of the root, or the rightmost. Here we choose the latter (it is probably the case that leftmost would work too). 

\begin{defn}[Labelled product of trees]
    Given two labelled trees $U,V$, of sizes $m$ and $n$ (i.e.\ $m+1$ and $n+1$ nodes in total), we define the labelled product $U*V$ as the set of labelled trees formed by
    \begin{enumerate}
        \item Attaching $V$ to the root of $U$ on the right, so that $V$ becomes the new rightmost root child;
        \item Assigning labels $0,1,\dots,m+n+1$ so that the labels assigned to the nodes which were in $U$ are in the same relative order as the initial labelling of $U$, and likewise for $V$.
    \end{enumerate}
\end{defn}

This suggests a natural recursive or inductive map $\Gamma$ from $\mcP_n$ to $\mcT_n$ (again, we stress that this does not work). In the following, if $S$ is a partial permutation of $[n]$ of length $m$, then let the \emph{standarisation} $\overline{S}$ of $S$ be the permutation of size $m$ whose elements are in the same relative order as $S$.

\begin{defn}[The incorrect map $\Gamma$]
To the empty permutation (of size 0) we assign the tree of size 0 (a single node with label 0), and to the permutation of size 1 we assign the tree with a root and a single leaf (labelled 0 and 1 respectively). Then, for a permutation of the form $P = L1R$ of size $n$ (where either $L$ or $R$ could be empty),  define the trees $V = \Gamma(\overline{L})$ and $U=\Gamma(\overline{R})$ (these exist by induction). Then find the tree $T=U\cdot V \in U*V$ for which:
\begin{itemize}
    \item the root has label 0,
    \item the rightmost leaf has label $n$,
    \item the other labels assigned to $U$ (if any) are the entries of $P$ which came from $R$, decreased by 1, and
    \item the other labels assigned to $V$ (if any) are the entries of $P$ which came from $L$, decreased by 1.
\end{itemize}
\end{defn}

The map $\Gamma$ works all way up to size 5 (for which there are 105 Callan trees or 23-1-4 avoiding permutations), in the sense that every 23-1-4 avoider maps to a unique, valid Callan tree. In \cref{table:size3,table:size4_wrong} we illustrate the map $\Gamma$ on $\mcP_3$ and $\mcT_3$ (resp.\ $\mcP_4$ and $\mcT_4$).

\begin{table}[t]
    \centering
    \caption{The six permutations in $\mcP_3$ and their corresponding trees in $\mcT_3$ under the map $\Gamma$. Beneath each permutation is its corresponding 5-tuple $F$. The 5-tuple $G$ for each tree matches the corresponding $F$.} \label{table:size3}
    {\footnotesize
    \renewcommand{\arraystretch}{1.5}
    \begin{tabular}{>{\centering}m{2cm} | >{\centering}m{2cm} || >{\centering}m{2cm} | >{\centering\arraybackslash}m{2cm}}
    $P \in \mcP_3$ & $\Gamma(P) \in \mcT_3$ & $P \in \mcP_3$ & $\Gamma(P) \in \mcT_3$  \\ \hline
    \vspace{1.5ex}
    \drawpermutate{{1/1,2/2,3/3}} \\ $(3,1,1,2,1)$ & \vspace{1.5ex} \begin{tikzpicture}[grow'=up, yscale=0.4, xscale=0.4]
    \node at (0,1) {0}
        child { node {1} }
        child { node {2} }
        child { node {3} };
    \end{tikzpicture} &
    \vspace{1.5ex}
    \drawpermutate{{1/1,3/2,2/3}} \\ $(2,2,1,1,1)$ & \vspace{1.5ex} \begin{tikzpicture}[grow'=up, yscale=0.4, xscale=0.4]
    \node at (0,1) {0}
    child { node {1} 
        child { node {2} }
    }
    child { node {3} };
    \end{tikzpicture} \\ \hline
    \vspace{1.5ex}
    \drawpermutate{{2/1,1/2,3/3}} \\ $(2,2,2,1,2)$ & \vspace{1.5ex} \begin{tikzpicture}[grow'=up, yscale=0.4, xscale=0.4]
    \node at (0,1) {0}
    child { node {2} }
    child { node {1} 
        child { node {3} }
    };
    \end{tikzpicture} &
    \vspace{1.5ex}
    \drawpermutate{{1/2,2/3,3/1}} \\ $(1,2,2,1,2)$ & \vspace{1.5ex} \begin{tikzpicture}[grow'=up, yscale=0.4, xscale=0.4]
    \node at (0,1) {0}
    child { node {1} 
        child {node {2} }
        child {node {3} }
    };
    \end{tikzpicture}  \\ \hline
    \vspace{1.5ex}
    \drawpermutate{{1/3,2/1,3/2}} \\ $(2,1,3,1,2)$ & \vspace{1.5ex} \begin{tikzpicture}[grow'=up, yscale=0.4, xscale=0.4]
    \node at (0,1) {0}
    child { node {1} }
    child { node {2} 
        child {node {3} }
    };
    \end{tikzpicture} & 
    \vspace{1.5ex}
    \drawpermutate{{3/1,2/2,1/3}} \\ $(1,3,3,0,3)$ & \vspace{1.5ex} \begin{tikzpicture}[grow'=up, yscale=0.4, xscale=0.4]
    \node at (0,1) {0}
    child { node {1} 
        child { node {2} 
            child {node {3} }
        }
    }; 
    \end{tikzpicture} \\ \hline
    \end{tabular}
    }
\end{table}

\begin{table}[!hp]
    \centering
    \caption{The 23 permutations in $\mcP_4$ and their corresponding trees in $\mcT_4$ under the map $\Gamma$. Beneath each permutation is its corresponding 5-tuple $F$. The 5-tuple $G$ for each tree matches the corresponding $F$, except for the trees $\Gamma(1243)$ which has $G=(3,2,1,2,1)$ and $\Gamma(1423)$ which has $G=(3,1,1,2,1)$.} \label{table:size4_wrong}
    {\scriptsize
    \renewcommand{\arraystretch}{1.5}
    \begin{tabular}{>{\centering}m{2cm} | >{\centering}m{2cm} || >{\centering}m{2cm} | >{\centering}m{2cm} || >{\centering}m{2cm} | >{\centering\arraybackslash}m{2cm}}
    $P \in \mcP_4$ & $\Gamma(P) \in \mcT_4$ & $P \in \mcP_4$ & $\Gamma(P) \in \mcT_4$ & $P \in \mcP_4$ & $\Gamma(P) \in \mcT_4$  \\ \hline
    \vspace{1.5ex} \drawpermutate{{1/1,2/2,3/3,4/4}} \\ $(4,1,1,3,1)$ & \vspace{1.5ex} \begin{tikzpicture}[grow'=up, scale=0.4]
    \node at (0,1) {0}
        child { node {1} }
        child { node {2} }
        child { node {3} }
        child { node {4} };
    \end{tikzpicture} &
    \vspace{1.5ex} \drawpermutate{{1/1,2/2,3/4,4/3}} \\ $(3,1,1,2,1)$ & \vspace{1.5ex} \begin{tikzpicture}[grow'=up, scale=0.4]
    \node at (0,1) {0}
        child { node {1} 
            child { node {2} }
        }
        child { node {3} }
        child { node {4} };
    \end{tikzpicture} & 
    \vspace{1.5ex} \drawpermutate{{1/1,2/3,3/2,4/4}} \\ $(3,2,1,2,1)$ & \vspace{1.5ex} \begin{tikzpicture}[grow'=up, scale=0.4]
    \node at (0,1) {0}
        child { node {2} } 
        child { node {1} 
            child { node {3} }
        }
        child { node {4} };
    \end{tikzpicture} \\ \hline
    \vspace{1.5ex} \drawpermutate{{1/1,2/3,3/4,4/2}} \\ $(2,2,1,2,1)$ & \vspace{1.5ex} \begin{tikzpicture}[grow'=up, scale=0.4]
    \node at (0,1) {0}
        child { node {1} 
            child { node {2} }
            child { node {3} }
        }
        child { node {4} };
    \end{tikzpicture} & 
    \vspace{1.5ex} \drawpermutate{{1/1,2/4,3/2,4/3}} \\ $(3,2,1,2,1)$ & \vspace{1.5ex} \begin{tikzpicture}[grow'=up, scale=0.4]
    \node at (0,1) {0}
        child { node {1} } 
        child { node {2} 
            child { node {3} }
        }
        child { node {4} };
    \end{tikzpicture} & 
    \vspace{1.5ex} \drawpermutate{{1/1,2/4,3/3,4/2}} \\ $(2,3,1,1,1)$ & \vspace{1.5ex} \begin{tikzpicture}[grow'=up, scale=0.4]
    \node at (0,1) {0}
        child { node {1}  
            child { node {2} 
                child { node {3} }
            }
        }
        child { node {4} };
    \end{tikzpicture} \\ \hline
    \vspace{1.5ex} \drawpermutate{{1/2,2/1,3/3,4/4}} \\ $(3,2,2,2,2)$ & \vspace{1.5ex} \begin{tikzpicture}[grow'=up, scale=0.4]
    \node at (0,1) {0}
        child { node {2} } 
        child { node {3} }
        child { node {1} 
            child { node {4} }
        };
    \end{tikzpicture} &
    \vspace{1.5ex} \drawpermutate{{1/2,2/1,3/4,4/3}} \\ $(2,3,2,1,2)$ & \vspace{1.5ex} \begin{tikzpicture}[grow'=up, scale=0.4]
    \node at (0,1) {0}
        child { node {2}  
            child { node {3} }
        }
        child { node {1} 
            child { node {4} }
        };
    \end{tikzpicture} &
    \vspace{1.5ex} \drawpermutate{{1/2,2/3,3/4,4/1}} \\ $(1,2,2,2,2)$ & \vspace{1.5ex} \begin{tikzpicture}[grow'=up, scale=0.4]
    \node at (0,1) {0}
        child { node {1} 
            child { node {2} }
            child { node {3} }
            child { node {4} }
        };
    \end{tikzpicture} \\ \hline
    \vspace{1.5ex} \drawpermutate{{1/2,2/4,3/1,4/3}} \\ $(2,2,2,2,2)$ & \vspace{1.5ex} \begin{tikzpicture}[grow'=up, scale=0.4]
    \node at (0,1) {0}
        child { node {2} } 
        child { node {1} 
            child { node {3} } 
            child { node {4} }
        };
    \end{tikzpicture} & 
    \vspace{1.5ex} \drawpermutate{{1/2,2/4,3/3,4/1}} \\ $(1,3,2,1,2)$ & \vspace{1.5ex} \begin{tikzpicture}[grow'=up, scale=0.4]
    \node at (0,1) {0}
        child { node {1}  
            child { node {2} 
                child { node {3} }
            }
            child { node {4} }
        };
    \end{tikzpicture} &
    \vspace{1.5ex} \drawpermutate{{1/3,2/1,3/2,4/4}} \\ $(3,1,3,2,2)$ & \vspace{1.5ex} \begin{tikzpicture}[grow'=up, scale=0.4]
    \node at (0,1) {0}
        child { node {1} } 
        child { node {3} }
        child { node {2} 
            child { node {4} }
        };
    \end{tikzpicture} \\ \hline
    \vspace{1.5ex} \drawpermutate{{1/3,2/1,3/4,4/2}} \\ $(2,3,3,1,2)$ & \vspace{1.5ex} \begin{tikzpicture}[grow'=up, scale=0.4]
    \node at (0,1) {0}
        child { node {1}  
            child { node {3} }
        }
        child { node {2} 
            child { node {4} }
        };
    \end{tikzpicture} &
    \vspace{1.5ex} \drawpermutate{{1/3,2/2,3/1,4/4}} \\ $(2,3,3,1,3)$ & \vspace{1.5ex} \begin{tikzpicture}[grow'=up, scale=0.4]
    \node at (0,1) {0}
        child { node {3} } 
        child { node {1}
            child { node {2} 
                child { node {4} }
            }
        };
    \end{tikzpicture} &
    \vspace{1.5ex} \drawpermutate{{1/3,2/2,3/4,4/1}} \\ $(1,3,3,1,3)$ & \vspace{1.5ex} \begin{tikzpicture}[grow'=up, scale=0.4]
    \node at (0,1) {0}
        child { node {1} 
            child { node {3} }
            child { node {2} 
                child { node {4} }
            }
        };
    \end{tikzpicture} \\ \hline
    \vspace{1.5ex} \drawpermutate{{1/3,2/4,3/1,4/2}} \\ $(2,1,3,2,2)$ & \vspace{1.5ex} \begin{tikzpicture}[grow'=up, scale=0.4]
    \node at (0,1) {0}
        child { node {1} } 
        child { node {2}
            child { node {3} }
            child { node {4} }
        };
    \end{tikzpicture} &
    \vspace{1.5ex} \drawpermutate{{1/3,2/4,3/2,4/1}} \\ $(1,3,3,1,3)$ & \vspace{1.5ex} \begin{tikzpicture}[grow'=up, scale=0.4]
    \node at (0,1) {0}
        child { node {1}
            child { node {2}
                child { node {3} }
                child { node {4} }
            }
        };
    \end{tikzpicture} & 
    \vspace{1.5ex} \drawpermutate{{1/4,2/1,3/2,4/3}} \\ $(3,1,4,2,2)$ & \vspace{1.5ex} \begin{tikzpicture}[grow'=up, scale=0.4]
    \node at (0,1) {0}
        child { node {1} } 
        child { node {2} }
        child { node {3} 
            child { node {4} }
        };
    \end{tikzpicture} \\ \hline
    \vspace{1.5ex} \drawpermutate{{1/4,2/1,3/3,4/2}} \\ $(2,2,4,1,2)$ & \vspace{1.5ex} \begin{tikzpicture}[grow'=up, scale=0.4]
    \node at (0,1) {0}
        child { node {1} 
            child { node {2} }
        }
        child { node {3} 
            child { node {4} }
        };
    \end{tikzpicture} & 
    \vspace{1.5ex} \drawpermutate{{1/4,2/2,3/1,4/3}} \\ $(2,2,4,1,3)$ & \vspace{1.5ex} \begin{tikzpicture}[grow'=up, scale=0.4]
    \node at (0,1) {0}
        child { node {2} } 
        child { node {1}
            child { node {3} 
                child { node {4} }
            }
        };
    \end{tikzpicture} &
    \vspace{1.5ex} \drawpermutate{{1/4,2/2,3/3,4/1}} \\ $(1,2,4,1,3)$ & \vspace{1.5ex} \begin{tikzpicture}[grow'=up, scale=0.4]
    \node at (0,1) {0}
        child { node {1} 
            child { node {2} }
            child { node {3} 
                child { node {4} }
            }
        };
    \end{tikzpicture} \\ \hline
    \vspace{1.5ex} \drawpermutate{{1/4,2/3,3/1,4/2}} \\ $(2,1,4,1,3)$ & \vspace{1.5ex} \begin{tikzpicture}[grow'=up, scale=0.4]
    \node at (0,1) {0}
        child { node {1} } 
        child { node {2}
            child { node {3} 
                child { node {4} }
            }
        };
    \end{tikzpicture} & 
    \vspace{1.5ex} \drawpermutate{{1/4,2/3,3/2,4/1}} \\ $(1,4,4,0,4)$ & \vspace{1.5ex} \begin{tikzpicture}[grow'=up, scale=0.4]
    \node at (0,1) {0}
        child { node {1} 
            child { node {2}
                child { node {3} 
                    child { node {4} }
                }
            }
        }; 
    \end{tikzpicture} & & \\ \hline
    \end{tabular}
    }
\end{table}

Before proceeding we make some observations about $\Gamma$.
\begin{prop}\label{prop:gamma_properties}
    Let $P\in\mcP_n$.
    \begin{itemize}
        \item[(a)] $\Gamma(P)$ is an increasing ordered tree, i.e.\ the labels increase as one steps from the root up to any leaf.
        \item[(b)] $\deg(\Gamma(P)) = \rmin(P)$.
        \item[(c)] $\ell(\Gamma(P)) = \asc(P)$.
        \item[(d)] $\dep(\Gamma(P)) = \lmin(P)$.
        \item[(e)] $\parent(\Gamma(P)) = \pi_1(P)$.
    \end{itemize}
\end{prop}

\begin{proof}
These all follow by construction and by induction on $n$.
\begin{itemize}
    \item[(a)] This is trivially true if $n=0$ or $n=1$. Otherwise assume it to be true for all sizes up to $N$, and take $n=N+1$. Then in $\Gamma(P)$, the labels are applied in the same relative order as those of $\Gamma(\overline{L})$ and $\Gamma(\overline{R})$, which by the inductive hypothesis are increasing. Since the root of $\Gamma(P)$ gets label 0 by construction, it follows that all labels in $\Gamma(P)$ are increasing, as required.
    
    \item[(b)] This is clearly true for sizes up to 4 (see \cref{table:size3,table:size4_wrong}). For larger sizes, it follows by induction: 
    \[\rmin(P) = \rmin(L1R) = \rmin(\overline{R})+1 = \deg(\Gamma(\overline{R})) + 1 = \deg(U)+1 = \deg(U\cdot V) = \deg(\Gamma(P)).\]
    
    \item[(c)] This is again true for sizes up to 4. For larger sizes, we use induction. If $R=\emptyset$ then $\asc(P) = \asc(\overline{L})$, and then $U = \Gamma(\overline{R}) = $ a single node, so $\Gamma(\overline{R})\cdot\Gamma(\overline{L})$ is a root with (relabelled) $V=\Gamma(\overline{L})$ as its only child. Hence
    \[ \asc(P) = \asc(\overline{L}) = \ell(\Gamma(\overline{L})) = \ell(\Gamma(\overline{R})\cdot\Gamma(\overline{L})) = \ell(\Gamma(P)) \]
    as required. If $R \neq \emptyset$ then 
    \begin{align*} 
    \asc(P) = \asc(L1R) &= \asc(\overline{L}) + \asc(\overline{R})+1\\
    &= \ell(\Gamma(\overline{L})) + \ell(\Gamma(\overline{R}))+1 \\
    &= \ell(\Gamma(\overline{R})\cdot \Gamma(\overline{L}))\\\
    &= \ell(\Gamma(P))
    \end{align*}
    as required (recall that $\ell$ is the number of leaves minus one).
    
    \item[(d)] This can again be checked for sizes up to 4 in \cref{table:size3,table:size4_wrong}. For larger sizes we use induction. If $L=\emptyset$ then $\lmin(P) = 1$, and since $V$ is a single node we will have the rightmost child of $U\cdot V$ being the single leaf with label $n$, so $\dep(\Gamma(P))=1$. If $L\neq \emptyset$ then the rightmost child of $U\cdot V$ is just $V$,
    and $\lmin(L1R) = \lmin(\overline{L})+1$, while $\dep(U\cdot V) = \dep(V)+1 = \lmin(\overline{L})+1$ by induction.
    
    \item[(e)] This can again be checked for sizes up to 4. For larger sizes we use induction. If $L=\emptyset$ then $\pi_1(P) =1$, and since $V$ is a single node we will have the rightmost child of $U\cdot V$ being the single leaf with label $n$, so $\parent(U\cdot V)=1$. 
    
    If $L\neq \emptyset$ then the rightmost child of $U\cdot V$ is just $V$. Now by induction $\parent(\Gamma(\overline{L})) = \pi_1(\overline{L})$. In $P=L1R$, there will be some number $r$ of entries of $R$ which are lower than the first entry $\pi_1(P)$, and so (also including the 1) we will have $\pi_1(P) = \pi_1(\overline{L})+r+1$. By construction, in $\Gamma(P)$  those $r$ labels (each minus one) will be assigned to $U$, and hence $\parent(\Gamma(P)) = r + \parent(\Gamma(\overline{L})) + 1 =\pi_1(\overline{L}) + r + 1 = \pi_1(P)$ as required.
\end{itemize}
\end{proof}

Unfortunately we do not always have that $f(\Gamma(P)) = u(P)$, which can be observed from size 4 (see \cref{table:size4_wrong}). In particular $u(1243) = 1$ while $f(\Gamma(1243)) = 2$, and $u(1423) = 2$ while $f(\Gamma(1423)) = 1$. This may not immediately seem like a big issue (we could just discard that statistic and potentially still have a bijection). However, it turns out to be a major problem. 

\begin{figure}[h]
\centering
    \drawpermutate{{1/2,2/6,3/3,4/5,5/1,6/4}} \hspace{1cm} \begin{tikzpicture}[grow'=up, scale=0.5]
        \node at (0,1) {0}
            child { node {3} }
            child { node {1} 
                child { node {2} }
                child { node {4} 
                    child { node {5} }
                }
                child { node {6} }
            };
    \end{tikzpicture}
    \caption{The permutation $P=263514$ and its map $T = \Gamma(P)$. Note that the tree on the right is not a valid Callan tree.}
    \label{fig:263514_wrong_tree}
\end{figure}
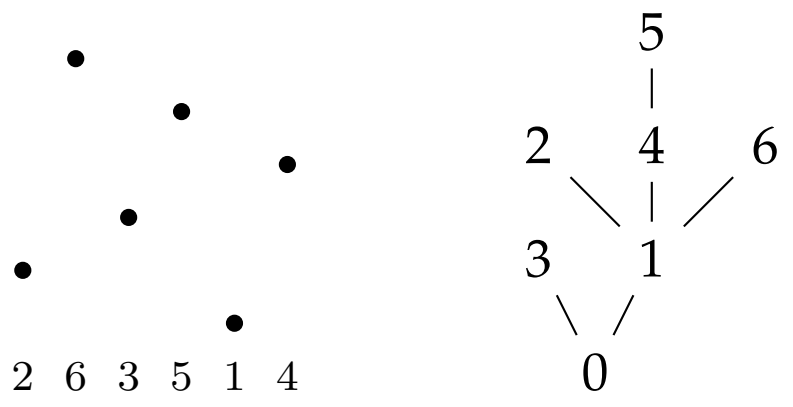

To see this, we must move to size 6. Consider $P=263514$. We have $\overline{L} = 1423$ and $\overline{R}=1$. The tree $\Gamma(\overline{L})$ can be found in \cref{table:size4_wrong}. We can attempt to apply $\Gamma$ to $P$, and illustrate the results in \cref{fig:263514_wrong_tree}.

While the statistics $F$ and $G$ do in fact match in this particular example, and the labels do increase as one steps from the root up to each leaf, the labels on the leaves do not increase from left to right. So $\Gamma(263514)$ is not a valid Callan tree. It is here that the problem of $f$ and $u$ becomes apparent: the leaf with label $2$ in $\Gamma(263514)$ comes from the leaf with label 1 in $\Gamma(1423)$, which did not match $u(1423) = 2$.

What we want then is a modification of $\Gamma$ which maps $u$ to $f$. This motivates the definition of $\theta$ in the next section.

\section{The map $\theta$} \label{sec:theta}

In order to construct a valid bijection from $\mcP_n$ to $\mcT_n$, we first need to define a bijective map $\theta$ from $\mcT_n$ to itself. It will be useful to define one further statistic on $\mcT_n$:
\[ g(T) = \min\{\parent(T), f(T)+1\} \]

\begin{defn}[The map $\theta: \mcT_n \to \mcT_n$]
Let $T\in\mcT_n$. If $n=0$ then $\theta$ acts as the identity. Otherwise, it is defined recursively, as follows.
\begin{enumerate}
    \item[(i)] If $\parent(T) = 1$, i.e.\ the node with label $n$ is a leaf attached the root: delete it, attach a new leaf with label 1 on the left of the tree, and increase all other labels by 1.
    
    \item[(ii)] Else if the node with label 1 is an internal node (not a leaf): Suppose 1 is the $i^\text{th}$ child of the root, with its own children $C_1,\dots,C_b$. Contract the node with label 1, by removing it and attaching its children to the root in the same location and the same order, then decreasing all labels by 1. Call the resulting tree $S$. Note that $S\in\mcT_{n-1}$ (this is exactly the reverse of the growth rule $\Omega_\text{pCat}$ as defined in \cref{sec:succession_rules}). Apply $\theta$ to $S$. Finally, to obtain $\theta(T)$ we increase all labels by 1 and re-insert the node with label 1 at its original location, i.e.\ underneath the $i,i+1,\dots,i+b-1$ children of the root of $\theta(S)$.
    
    \item[(iii)] Otherwise 1 is a leaf, and hence the leftmost child of the root. In this case delete this leaf and decrease all labels by 1, and call this tree $Q$. Now apply $\theta$. Then to $\theta(Q)$ we increase all labels except 1 by 1, attach a new leaf on the left, and give it label 2, obtaining tree $Q'$. In $Q'$, 1 will be an internal node (this follows by induction), with children $C_1,\dots,C_b$. Say $1$ is the $i^\text{th}$ child of the root, for some $i\geq2$. Let $X$ be the $(i-1)^\text{th}$ subtree attached to the root of $Q'$, i.e.\ the one immediately to the left of 1. Then detach $X$ from the root of $Q'$ and reattach it to 1 so that it becomes the leftmost child of 1. Then detach $C_b$ from 1 and attach it to the root on the right of 1, so that it becomes the new $i^\text{th}$ child of the root. This resulting tree is $\theta(T)$.
\end{enumerate}
\end{defn}

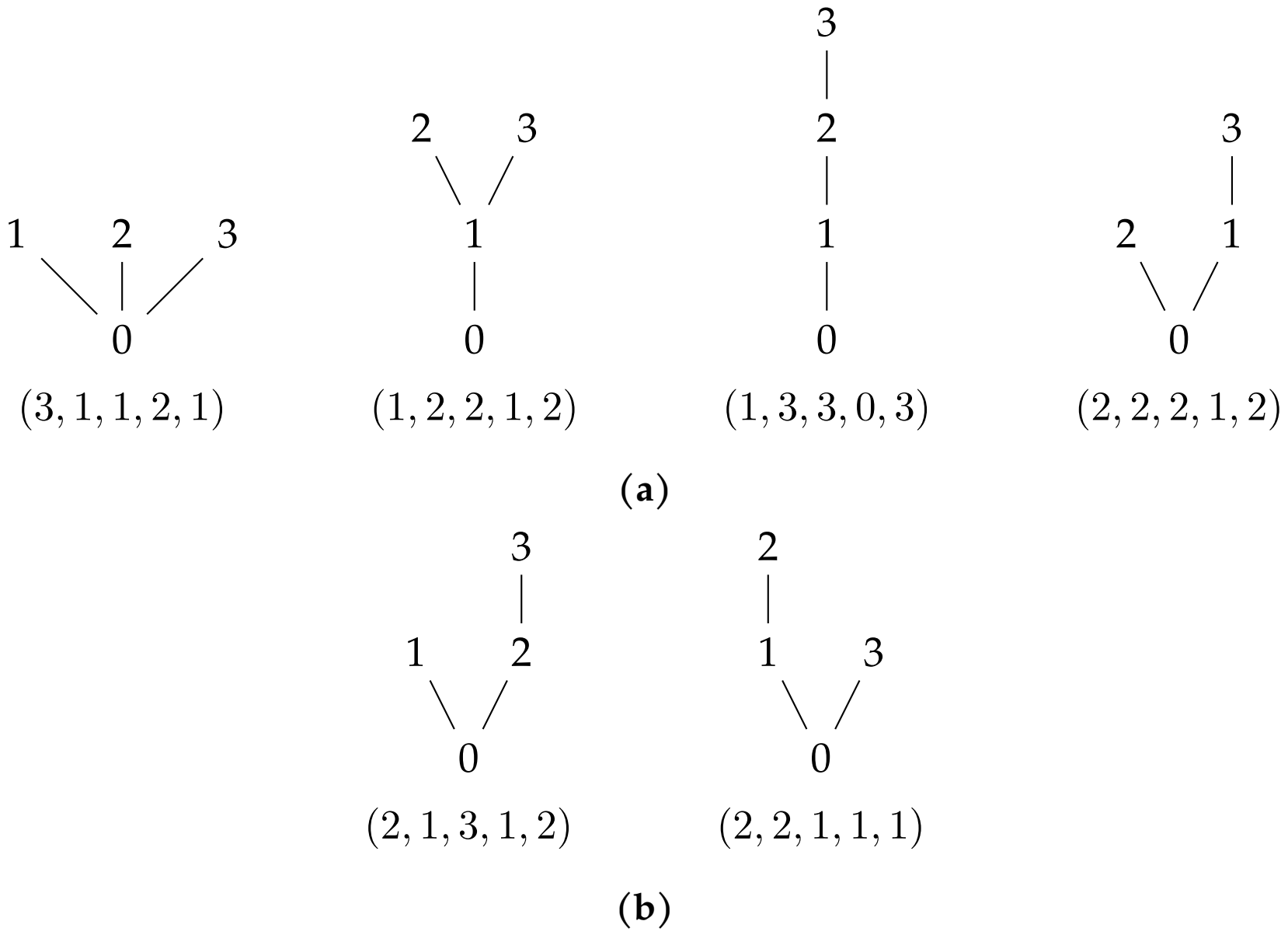
\begin{figure}[h]
\centering
\begin{subfigure}{\textwidth}
\centering
\begin{tikzpicture}[grow'=up, scale=0.6]
\node at (0,1) {0}
    child { node {1} }
    child { node {2} }
    child { node {3} }
;
\node at (0,0) {$(3,1,1,2,1)$};

\node at (5,1) {0}
    child{ node {1}
        child { node {2} }
        child { node {3} }
    }
;
\node at (5,0) {$(1,2,2,1,2)$};

\node at (10,1) {0}
    child { node {1} 
        child {node {2}
            child { node {3} }
        }
    }
;
\node at (10,0) {$(1,3,3,0,3)$};

\node at (15,1) {0}
    child { node {2} }
    child { node {1} 
        child { node{3} }
    }
;
\node at (15,0) {$(2,2,2,1,2)$};

\end{tikzpicture}
\caption{}
\end{subfigure}

\begin{subfigure}{10cm}
\centering
\begin{tikzpicture}[grow'=up, scale=0.6]
\node at (0,1) {0}
    child { node {1} }
    child { node {2} 
        child { node{3} }
    }
;
\node at (0,0) {$(2,1,3,1,2)$};

\node at (5,1) {0}
    child { node {1} 
        child { node {2} }
    }
    child { node {3} }
    ;
\node at (5,0) {$(2,2,1,1,1)$};

\end{tikzpicture}
\caption{}
\end{subfigure}

\caption{$\theta$ acts as the identity on the four trees depicted in (a), while it swaps the two trees depicted in (b). The 5-tuple below each tree is $G$.}
\label{fig:trees3}
\end{figure}

The map $\theta$ is the identity on $\mcT_1$ and $\mcT_2$. On $\mcT_3$, it fixes four of the six trees, and swaps two, as per Figure \ref{fig:trees3}.

We make the following observations about $\theta$.

\begin{prop}
Let $T \in \mcT_n$.
\begin{itemize}
    \item[(a)] $\theta$ really is a map from $\mcT_n$ to itself, i.e.\ $\theta(T) \in \mcT_n$.
    \item[(b)] $\deg(\theta(T)) = \deg(T)$.
    \item[(c)] $\ell(\theta(T)) = \ell(T)$.
    \item[(d)] $f(\theta(T)) = g(T)$.
\end{itemize}
\end{prop}

\begin{proof}
    These all follow by induction. Let $T\in\mcT_n$.
    \begin{itemize}
        \item[(a)] $\theta$ acts as the identity for $n\leq2$, and for $n=3$ its action is illustrated in \cref{fig:trees3}. For larger $n$ we use induction. If we apply case (i) then it is clear that if $T\in\mcT_n$ then $\theta(T)\in\mcT_n$. If we apply case (ii) then $S\in\mcT_{n-1}$, and then by induction $\theta(S) \in \mcT_{n-1}$ also. Inserting 1 at its original location is just the $\Omega_\text{pCat}$ operation on Callan trees, so $\theta(T)\in\mcT_n$. Finally if we apply case (iii) then by induction the tree $\theta(Q) \in \mcT_{n-1}$. Note that 1 must be an internal node in $\theta(Q)$ (if it were a leaf then we would have applied case (i) to $Q$, i.e.\ $n-1$ was a root child of $Q$, but then $n$ must have been a root child of $T$, a contradiction). The remaining actions we apply in case (iii) do not affect the Callan tree properties, so $\theta(T)\in\mcT_n$.

        \item[(b)] This is clear for $n\leq3$, and when we apply case (i). For cases (ii) and (iii) it follows by induction: $\deg$ is preserved when applying $\theta$ to $S\in\mcT_{n-1}$ in case (ii) or $Q\in\mcT_{n-1}$ in case (iii), and then the remaining operations recover $\deg(T)$.

        \item[(c)] The argument for $\ell$ is analogous to $\deg$.

        \item[(d)] This can be checked for $n\leq 3$. For larger $n$, we work through the cases.
        \begin{itemize}
            \item[(i)] If $n$ is a child of the root of $T$ then $g(T) = \parent(T) = 1$. Then $\theta(T)$ will have $f(\theta(T))=1$ (since we have leftmost leaf 1) as required.
            \item[(ii)] If 1 is internal and $n$ is not a root child, then observe that $f(T) = f(S)+1$ and $f(\theta(T)) = f(\theta(S))+1 = g(S)+1$ by induction. Now there are two sub-cases:
            \begin{itemize}
                \item If $n-1$ is a root child of $S$ (i.e.\ $\parent(S) =1 = g(S)$) then $n$ must be a child of 1 in $T$ (because $n$ was not a root child in $T$). So $\parent(T)=2 = g(T)$ and hence $f(\theta(T)) = g(S)+1 = g(T)$ as required.
                \item If $n-1$ is not a root child of $S$ then $\parent(T) = \parent(S)+1$, and hence
                \begin{align*} g(T) = \min\{\parent(T),f(T)+1\} &= \min\{\parent(S)+1,f(S)+2\} \\ &= 1+\min\{\parent(S),f(S)+1\} \\ &= 1 + g(S) \\ &= f(\theta(T)). \end{align*}
            \end{itemize}
            \item[(iii)] If 1 is a leaf of $T$ and $n$ is not a root child, then $f(T)=1 $ and $g(T) = 2$. Now $n-1$ is not a root child of $Q$, so $f(\theta(Q)) = g(Q) \geq 2$ by induction. To get to $\theta(T)$ we attach a leftmost leaf with label 2. After shifting the subtree to left of 1 up and the rightmost child of 1 down, we still have 2 being the leftmost leaf, and hence $f(\theta(T)) = 2 = g(T)$ as required.
        \end{itemize}
    \end{itemize}
\end{proof}

\begin{figure}
\centering
{\small
\begin{tikzpicture}[grow'=up, scale=0.4]
\node at (0,0) {0}
    child { node {1} 
        child { node {2} }
    }
    child { node {3} }
    child { node {4} };
\node at (-4,5) {0}
    child { node {1} }
    child { node {2} 
        child { node {3} }
    }
    child { node {4} };
\node at (4,5) {0}
    child { node {1} }
    child { node {2} }
    child { node {3} 
        child { node {4} }
    };
\draw [thick, ->] (-2,7) to [bend left] (2,7);
\draw [thick, ->] (4,4.1) to [bend left] (2,1.6);
\draw [thick, ->] (-2,1.6) to [bend left] (-4,4.1);
\end{tikzpicture}
}
\caption{One of the 3-cycles in $\mcT_4$ under the action of $\theta$.}
\label{fig:theta_3cycle}
\end{figure}
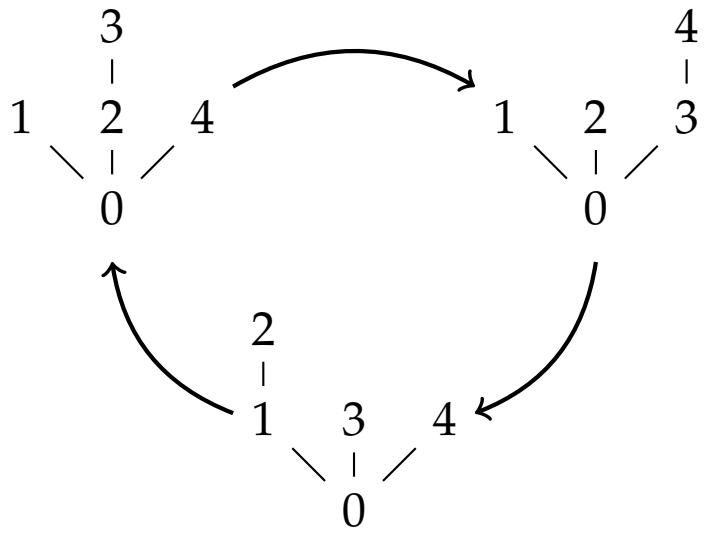

\begin{rem} 
Note that while $\theta$ is an involution on $\mcT_n$ for $n\leq3$, this does not hold for larger $n$. See for example \cref{fig:theta_3cycle}, where a 3-cycle in $\mcT_4$ under the action of $\theta$ is shown.
\end{rem}

To show that $\theta$ really is a bijective map from $\mcT_n$ to itself, we define the inverse map $\theta^{-1} = \phi$. To do so, we make some further observations:
\begin{itemize}
    \item If 1 is a root child of $\theta(T)$ then we must have obtained $\theta(T)$ from $T$ by applying case (i) (because 1 is always internal after applying cases (ii) or (iii)).
    \item Suppose  $f(\theta(T)) = 2$ and we obtained $\theta(T)$ from $T \in \mcT_n$ by applying case (ii). Let $S$ be the tree obtained by contracting vertex 1 in $T$ and decreasing all labels by 1. Then $f(\theta(T)) = 2 = f(\theta(S))+1$, so $f(\theta(S)) = 1 = g(S)$. This means $n-1$ is a root child of $S$. But $n$ is not a root child of $T$ (else we would have applied case (i) to $T$), which means $n$ must be a child of 1 in $T$. This is only possible if 1 is the rightmost child of the root in $T$. Then by construction 1 will also be the rightmost root child of $\theta(T)$.
    \item When case (iii) is applied to $T$ we will always have $f(\theta(T)) = 2$ by construction.
    \item It follows from the above points that if $f(\theta(T)) = 2$ and 1 is \emph{not} the rightmost child of the root in $\theta(T)$, then $\theta(T)$ was obtained from $T$ by applying case (iii).
    \item In all other cases, i.e.\ if $f(\theta(T)) \geq 3$ or $f(\theta(T))=2$ and 1 is the rightmost child of the root, then case (ii) must have been applied.
\end{itemize}

The above observations then allow us to define $\phi$ recursively, as follows.

\begin{defn}[The inverse map $\theta^{-1} = \phi : \mcT_n \to \mcT_n$]
Let $T\in \mcT_n$.
\begin{enumerate}
    \item[(i)] If $f(T)=1$, i.e.\ the node with label 1 is a leaf attached to the root: delete it, decrease all labels by 1, and attach a new leaf on the right with label $n$.
    \item[(iii)] Else if $f(T)=2$ and 1 is not the rightmost child of the root: Let 1 be the $i^\text{th}$ child of the root, let the children of 1 be $C_1,\dots,C_b$, and let $Y$ be the $(i+1)^\text{th}$ subtree of the root (immediately to the right of 1). Detach $C_1$ from 1 and reattach it to the root to the left of 1. Then detach $Y$ from the root and reattach it to 1 so that it is 1's rightmost child. Now 2 (a leaf, since $f(T)=2$) must be a root child. Delete it, and decrease all remaining labels (except 1) by 1. Call this tree $S$. Apply $\phi$ to $S$. Finally, attach 1 as a leaf on the left of the root, and increase all other labels by 1.
    \item[(ii)] Otherwise $f(T) \geq 3$ or $f(\theta(T))=2$ and 1 is the rightmost child of the root: In this case, let 1 be the $i^\text{th}$ child of the root with children $C_1,\dots,C_b$. Contract 1 by attaching its children to the root, in the same location and in the same order, and then decreasing all remaining labels by 1. Then apply $\phi$ to this tree, obtaining $T'$. Finally increase all labels by 1 and re-insert 1 in its original location, i.e.\ underneath the $i,i+1,\dots,i+b-1$ children of the root of $T'$.
\end{enumerate}
\end{defn}

It is easy to see that $\phi$ is just composed of the operations of $\theta$ in reverse. It again acts as the identity on $\mcT_1$ and $\mcT_2$, and fixes four of the six trees in $\mcT_3$ while swapping the other two. See \cref{fig:trees3}.

The following is another nice property.
\begin{lem}\label{lem:preorder}
If $T$ is labelled in preorder then $\theta(T)$ is also labelled in preorder.
\end{lem}
\begin{proof}
This follows by induction. It holds true for $n=1,2,3$ (note that both trees in \cref{fig:trees3} (b) are labelled in preorder). For larger sizes, we work through the cases. Let $T\in\mcT_n$ be labelled in preorder, and note that 1 must therefore be the leftmost child of the root.
\begin{enumerate}
    \item[(i)] If $n$ is a child of the root of $T$ and we remove it, the resulting tree is still in preorder. Then after attaching a new leaf labelled 1 on the left and increasing all other labels, the tree is still in preorder.

    \item[(ii)] If $1$ is internal and we contract it and decrease all labels, then the resulting tree $S$ is still in preorder. By induction $\theta(S)$ is also in preorder. Finally re-inserting 1 at its original location (the left child of the root) will maintain preorder.

    \item[(iii)] If 1 is a leaf then by deleting it, decreasing all labels by 1, and applying $\theta$, the resulting tree $\theta(Q)$ is in preorder by induction. Note that 1 must be the leftmost root child of $\theta(Q)$. If we attach a leaf on the left and give it label 2 (and increase the other labels except 1), the result will not be in preorder. But then by moving the leaf 2 up to be the leftmost child of 1, and moving the rightmost child of 1 down to the root, we regain preorder.
\end{enumerate}
\end{proof}

\section{A valid bijection}\label{sec:correct_bijection}

We now consider how the map $\theta$ can help in correcting the issue with $\Gamma$. Recall that $\theta$ preserves $\deg$ and $\ell$, and we have $f(\theta(T)) = g(T) = \min\{\parent(T), f(T)+1\}$. Suppose that we do in fact have some valid bijection $\Psi: \mcP_n \to \mcT_n$ which maps the whole tuple $F$ to $G$ (we will define such a $\Psi$ shortly). Then for some $P$ with $\Psi(P) = T$, observe that 
\[g(T) = \min\{\parent(T),f(T)+1\} = \min\{\pi_1(P), u(P)+1\} =: q(P).\]
Now take some $P=L1R$ with $R \neq \emptyset$, and consider $u(P)$. If $P \in \mcP_n$, then in order to avoid 23-1-4, every element of $R$ must be below the lowest ascent top of $L$. So the lowest ascent top of $P$ is either the lowest ascent top of $R$ (if such exists), or the first entry of $R$ (which must form an ascent top in $P$, since it is preceded by 1), whichever is smaller. 

This then motivates the definition of $\theta$, and why we want $f(\theta(T)) = g(T)$. If we can map a permutation $P$ to a tree $T$ and map $u(P)$ to $f(T)$, then we will avoid the kind of issue that arose with 263514.

We thus define the recursive map $\Psi$ in almost the same way as $\Gamma$, with one twist. 

\begin{defn}[The correct bijection $\Psi : \mcP_n \to \mcT_n$]
Let $P\in\mcP_n$. If $n\leq3$ then $\Psi$ coincides with $\Gamma$, i.e.\ $\Psi(P) = \Gamma(P)$. For larger sizes, take $P=L1R$. Now define $V=\Psi(\overline{L})$ and $U=\theta(\Psi(\overline{R}))$. Then proceed as in the definition of $\Gamma$: find the tree $T=U\cdot V \in U*V$ for which:
\begin{itemize}
    \item the root has label 0,
    \item the rightmost leaf has label $n$,
    \item the other labels assigned to $U$ (if any) are the entries of $P$ which came from $R$, decreased by 1, and
    \item the other labels assigned to $V$ (if any) are the entries of $P$ which came from $L$, decreased by 1.
\end{itemize}
Note that we only apply $\theta$ to $\Psi(R')$, not $\Psi(L')$.
\end{defn}

At size 4, $\Psi$ matches $\Gamma$ with two exceptions: we swap the trees corresponding to permutations 1243 and 1423, giving
the pairs
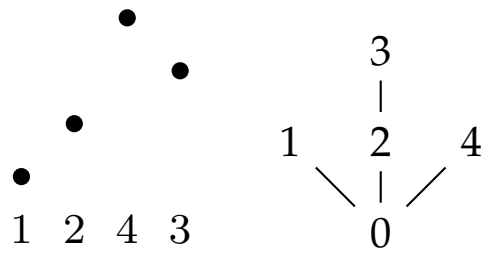
\begin{center}
    \drawpermutate{{1/1,2/2,3/4,4/3}}\;\;
    {\footnotesize
    \begin{tikzpicture}[grow'=up, scale=0.4]
    \node at (0,1) {0}
        child { node {1} } 
        child { node {2} 
            child { node {3} }
        }
        child { node {4} };
    \end{tikzpicture}
    }
    \hspace{2cm}
    \drawpermutate{{1/1,2/4,3/2,4/3}}\;\;
    {\footnotesize
    
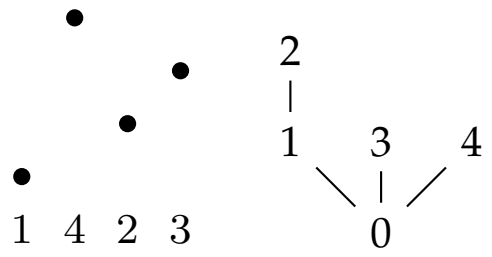
\begin{tikzpicture}[grow'=up, scale=0.4]
    \node at (0,1) {0}
        child { node {1} 
            child { node {2} }
        }
        child { node {3} }
        child { node {4} };
    \end{tikzpicture}
    }
\end{center}

This then corrects the problem with 263514, which now gives a valid Callan tree:
\begin{center}
    \drawpermutate{{1/2,2/6,3/3,4/5,5/1,6/4}} \hspace{1cm} 
    {\footnotesize
    \begin{tikzpicture}[grow'=up, scale=0.5]
        \node at (0,1) {0}
            child { node {3} }
            child { node {1} 
                child { node {2}
                    child { node {4} }
                }
                child { node {5} }
                child { node {6} }
            };
    \end{tikzpicture}
    }
\end{center}

\begin{prop}\label{prop:psi_properties}
Let $P\in\mcP_n$.
\begin{itemize}
    \item[(a)] $\deg(\Psi(P)) = \rmin(P)$, $\ell(\Psi(P)) = \asc(P)$, $\dep(\Gamma(P)) = \lmin(P)$ and $\parent(\Psi(P)) = \pi_1(P)$.
    \item[(b)] $f(\Psi(P)) = u(P)$.
    \item[(c)] $\Psi(P)$ is a valid Callan tree, i.e.\ $\Psi(P) \in \mcT_n$.
\end{itemize}
\end{prop}

\begin{proof}\phantom{sdflkj}
    \begin{itemize}
        \item[(a)] These all follow by the same arguments as for $\Gamma$, in the proof of \cref{prop:gamma_properties}: $\dep$ and $\parent$ are not affected by $\theta$ since it is only applied to $U$, and $\theta$ preserves $\deg$ and $\ell$.
        
        \item[(b)] This can be checked for sizes $n\leq 3$. For larger sizes, we use induction. If $R=\emptyset$ then $u(P) = u(\overline{L})+1$, and $f(\Psi(P)) = f(\Psi(\overline{L}))+1 = u(\overline{L})+1$ as required. If $L=\emptyset$ then $u(P) = q(\overline{R}) = \min\{\pi_1(\overline{R}),u(\overline{R})+1\}$. Now $\Psi(P)$ is just $\theta(\Psi(\overline{R}))$ with a leaf attached on the right, so 
        \[f(\Psi(P)) = f(\theta(\Psi(\overline{R}))) = g(\Psi(\overline{R})) = \min\{\parent(\Psi(\overline{R})),f(\Psi(\overline{R}))+1\} = \min\{\pi_1(\overline{R}),u(\overline{R})+1\} = u(P) \]
        as required. More generally, if $R\neq \emptyset$, consider the sequence of operations. Start with $R$, and define $w=q(\overline{R})$. Then we apply $\Psi$, and by induction 
        \[ g(\Psi(\overline{R})) = \min\{\parent(\Psi\overline{R})),f(\Psi(\overline{R}))+1\} = \min\{\pi_1(\overline{R}),u(\overline{R})+1\} = q(\overline{R}) = w.\]
        Then we apply $\theta$, and by construction $f(\theta(\Psi(\overline{R}))) = g(\Psi(\overline{R})) = w$. Finally, we construct the tree $\Psi(P)$ and assign labels to the nodes. The label $u(P)$ will be assigned to $U$ (because the smallest ascent top in $P$ is in $R$). That label will be the $q(\overline{R})=w^\text{th}$ of $R$ to be assigned to $U$, and since $w=f(\theta(\Psi(\overline{R})))$, it will thus be assigned to the leftmost leaf of $U$, which is to say the leftmost leaf of $\Psi(P)$, as required.

        \item[(c)] By induction, $\Psi(\overline{L})$ and $\theta(\Psi(\overline{R}))$ are valid Callan trees. So in $\Psi(P)$, the labels increase as one steps from the root up to any leaf. Moreover within $U$ or $V$, the labels of the leaves increase from left to right. If $L=\emptyset$ or $\asc(\overline{L})=0$, then the only leaf in $V$ has label $n$ and so we are done. Otherwise in $P=L1R$, every entry in $R$ is less than the lowest ascent top of $L$. That is, every label assigned to $U$ will be smaller than the the label of the leftmost leaf of $V$. Hence all the labels the leaves of $\Psi(P)$ increase from left to right, as required.
    \end{itemize}
\end{proof}

To define the inverse operation of $\Psi$, it will be helpful to have the following definition.
\begin{defn}[Product of permutations]
    Given two permutations $L$ and $R$ of sizes $m$ and $n$ respectively, we define the product $L*R$ to be the set of permutations of the form $L'1R'$, where
    \begin{enumerate}
        \item $|L'|=m$ and $|L'|=n$;
        \item $\overline{L'} = L$ and $\overline{R'}=R$.
    \end{enumerate}
\end{defn}

Then we define $\Lambda:\mcT_n \to \mcP_n$ as the inverse of $\Psi$ by simply reversing its operations.
\begin{defn}[The inverse operation $\Psi^{-1} = \Lambda:\mcT_n \to \mcP_n$]
    If $n=0$ or $n=1$ then $\Lambda$ is just the identity. Otherwise let $T \in \mcT_n$, and let $U$ and $V$ be the trees such that $T\in U*V$. By induction there exist permutations $L$ and $R$ such that $\phi(U) = \Psi(R)$ and $V = \Psi(L)$. Then we define $\Lambda(T)$ to be the permutation $P \in L*R$ such that
    \begin{itemize}
        \item the entries of $P$ to the left of 1 are the labels of the rightmost root child of $P$, increased by 1 (except for the label $n$), and
        \item the entries of $P$ to the right of 1 are all the other labels of $P$, increased by 1 (except for the root 0).
    \end{itemize}
\end{defn}

\begin{prop}
The maps $\Psi$ and $\Lambda$ are inverses, and hence bijections $\mcP_n \leftrightarrow \mcT_n$.
\end{prop}

\begin{proof}
    $\Lambda$ simply takes the operations of $\Psi$ and reverses them.
\end{proof}

Now by \cref{lem:preorder} we have an additional nice property of $\Psi$.
\begin{thm}\label{thm:preorder_213}
    If $P$ avoids 213 then $\Psi(P)$ is labelled in preorder.
\end{thm}
\begin{proof}
    Once again this follows by induction. It can be checked manually for sizes up to 4. For larger sizes, let $P=L1R$. Then all elements of $L$ are greater than those of $R$. Now $\overline{L}$ and $\overline{R}$ individually avoid 213, so by induction and by \cref{lem:preorder}, $\theta(\Psi(\overline{R}))$ and $\Psi(\overline{L})$ are labelled in preorder. Then in $\Psi(P)=UV$, the labels assigned to $U$ (from $R$) are all smaller than those assigned to $V$ (from $L$), and hence $\Psi(P)$ is labelled in preorder.
\end{proof}

Note that the reverse implication of \cref{thm:preorder_213} now immediately follows, since 213 avoiding permutations and preorder-labelled Callan trees are both counted by the Catalan numbers (the latter is really just the set of ordered trees).

\begin{proof}[Proof of \cref{thm:main_thm}]
The maps $\Psi:\mcP_n \to \mcT_n$ and its inverse $\Lambda:\mcT_n \to \mcP_n$ are bijections. By \cref{prop:psi_properties}, the 5-tuples
\[ F=(\rmin, u, \pi_1, \asc, \lmin) \quad \text{and} \quad G=(\deg, f, \parent, \ell, \dep)\]
are mapped to one another.
\end{proof}

\begin{proof}[Proof of \cref{thm:pn_in_dist}]
This is an immediate consequence of \cref{thm:main_thm,thm:H_G_isomorphic}.
\end{proof}

\section{Open questions and further work}\label{sec:open_questions}

We collect here a few open questions regarding 23-1-4 avoiding permutations, and the avoidance of vincular patterns of length 4 more generally.

\subsection{A succession rule for 23-1-4}

By \cref{thm:main_thm} we know that 23-1-4 avoiding permutations are counted by the powered Catalan numbers. However, the bijection $\Psi$ between the permutations and Callan trees is recursive, and so to find the tree corresponding to any particular permutation requires repeatedly factorising the permutation and working backwards until the factors are small and the corresponding trees simple. A ``direct'' bijection, where one can simply read the permutation and compute the tree without having to factorise or work backwards, would be an improvement. Unfortunately (despite much effort on the part of the authors) we do not have such a bijection at this time.

Similarly the results given here do not give a succession rule for 23-1-4 avoiding permutations, or at least not directly. Given a permutation $P\in\mcP_n$ one can compute a set of ``successors'' by first finding the tree $T=\Psi(P)$, computing its successors under $\Omega_\mcT$, and then applying $\Lambda$ to each of these. For example, with $P=123$, one can look in \cref{table:size4_wrong} (keeping in mind the need to swap the trees for 1243 and 1423) to find the children:\\[-1ex]

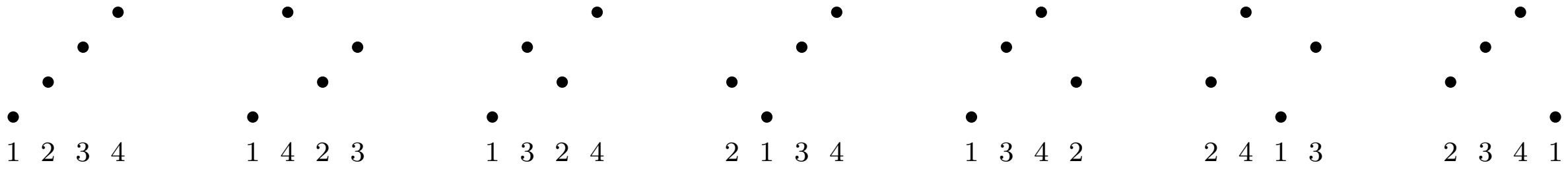
\begin{center}
\drawpermutate{{1/1,2/2,3/3,4/4}} \hspace{2em} \drawpermutate{{1/1,2/4,3/2,4/3}} \hspace{2em} \drawpermutate{{1/1,2/3,3/2,4/4}} \hspace{2em} \drawpermutate{{1/2,2/1,3/3,4/4}} \hspace{2em} \drawpermutate{{1/1,2/3,3/4,4/2}} \hspace{2em} \drawpermutate{{1/2,2/4,3/1,4/3}} \hspace{2em} \drawpermutate{{1/2,2/3,3/4,4/1}} 
\end{center}
Similarly, with $P=213$ the implied children are\\[-1ex]

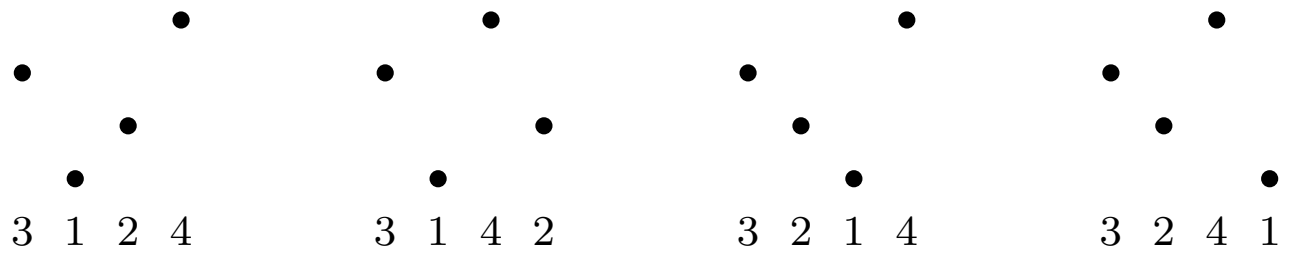
\begin{center}
    \drawpermutate{{1/3,2/1,3/2,4/4}} \hspace{2em} \drawpermutate{{1/3,2/1,3/4,4/2}} \hspace{2em} \drawpermutate{{1/3,2/2,3/1,4/4}} \hspace{2em} \drawpermutate{{1/3,2/2,3/4,4/1}}
\end{center}

This may yet lead to a direct succession rule for 23-1-4 avoiding permutations, but as yet we have been unable to find one.

\subsection{Other Wilf-equivalences}

As per \cref{table:big} there appear to be two unproven Wilf-equivalences for permutations avoiding a single vincular pattern of length 4.
\begin{conj}\phantom{dslkjf}
\begin{enumerate}
    \item The following four vincular patterns are Wilf-equivalent:
    \[ \text{2-14-3 } \equiv \text{ 2-41-3 } \equiv \text{ 14-2-3 } \equiv \text{ 3-2-14}.\]
    \item The following two vincular patterns are Wilf-equivalent:
    \[ \text{13-24 } \equiv \text{ 24-13}.\]
\end{enumerate}
\end{conj}
It is possible that a factorisation argument, similar to the one we use to prove \cref{thm:main_thm}, might be applied to either of the above sets of patterns.

\section*{Declaration of AI use}
Claude Opus 5.5 was used to clarify what went wrong with the incorrect bijection $\Gamma$, and how to correct it using the map $\theta$. It was also used to generate Python code to implement the maps $\theta$, $\Psi$ and $\Lambda$, and verify that \cref{thm:main_thm} held for small $n$. No part of the text of this manuscript was written using any AI tool, nor were any figures generated using AI. The authors take full responsibility for all statements, proofs, and other content in this manuscript.

\section*{Acknowledgements}
N.\ Britt was supported by a Small Grant from the School of Mathematics and Statistics at the University of Melbourne.

\sloppy
\printbibliography

\end{document}